\documentclass[11pt,a4paper]{article}
\usepackage[hmargin=27mm,vmargin=25mm]{geometry}
\usepackage[T1]{fontenc}
\usepackage{lmodern,microtype,amsmath,amssymb,amsthm,mathtools}
\usepackage{enumitem,needspace}
\usepackage{xcolor}
\usepackage[colorlinks=true,linkcolor=blue!45!black,citecolor=blue!45!black,urlcolor=blue!45!black]{hyperref}
\hypersetup{pdftitle={Berge vertex-pancyclicity and Berge panconnectedness from Berge Hamilton cycles},pdfauthor={Ailian Chen and Zihao Wei}}
\setlist[enumerate]{itemsep=2pt,topsep=4pt}
\newtheorem{theorem}{Theorem}[section]
\newtheorem{lemma}[theorem]{Lemma}
\newtheorem{proposition}[theorem]{Proposition}
\newtheorem{corollary}[theorem]{Corollary}
\newcommand{\ind}{\mathbf{1}}
\newcommand{\cF}{\mathcal F}
\newcommand{\cH}{\mathcal H}
\numberwithin{equation}{section}
\title{\textbf{Berge vertex-pancyclicity and Berge panconnectedness\\from Berge Hamilton cycles}}
\author{Ailian Chen and Zihao Wei}
\date{}
\makeatletter
\renewcommand{\@maketitle}{\begin{center}{\large\@title\par}
\vspace{0.55em}{\normalsize\textbf{\@author}\par}
\vspace{0.35em}{\small School of Mathematics and Statistics, Fuzhou University, Fuzhou, Fujian 350108, China\par
Corresponding author: Ailian Chen (\href{mailto:elian1425@fzu.edu.cn}{elian1425@fzu.edu.cn})\par
Zihao Wei: \href{mailto:2193318775@qq.com}{2193318775@qq.com}\par}
\end{center}\vspace{0.35em}}
\makeatother
\begin{document}
\maketitle
\begin{abstract}
Let $C$ be a Berge Hamilton cycle in a simple $n$-vertex hypergraph, where $n\ge4$.
Let $H_C$ be the spanning subhypergraph consisting of the supporting edges of $C$, and let
$\sigma(C)$ be the sum of their two smallest sizes. If $\sigma(C)\ge\max\{n,5\}$, then $H_C$ contains a Berge cycle of length two
and each vertex is a base vertex of a Berge cycle of every length $3,\ldots,n$.
If $\sigma(C)\ge n+1$, or $n\ge7$ is odd and $\sigma(C)\ge n$, then every pair of distinct
vertices is joined in $H_C$ by Berge paths of all lengths $3,\ldots,n-1$, and also of length two
except possibly when $n=\sigma(C)=7$. The size-sum bounds for the prescribed-vertex and
prescribed-endpoint conclusions are sharp.
For $r$-uniform hypergraphs with $3\le r<n<2r$, we strengthen the known Berge pancyclicity result for $H_C$
by establishing Berge vertex-pancyclicity and Berge panconnectedness.
At $n=2r\ge6$, we prove Berge pancyclicity and Berge vertex-pancyclicity of $H_C$ without any
additional edge, answering Question~2 of Bailey, Hollars, Li and Luo at equality.
Combining our results with known Hamiltonicity theorems, we obtain the sharp minimum degree
threshold $r-1$ for Berge panconnectedness when $3\le n/2<r<n$. For systems of $n$ $r$-uniform hypergraphs
on the same $n$ vertices, $3\le r<n\le2r$, minimum degree $r$ in every layer is sharp for
rainbow Berge pancyclicity and rainbow Berge vertex-pancyclicity.
The latter condition also ensures rainbow Berge panconnectedness when $n<2r$.
\end{abstract}

\section{Introduction}

We study Berge cycles and paths with prescribed vertices using only the supporting edges of a
Berge Hamilton cycle. We obtain sharp conditions on the sum of the sizes of any two supporting
edges, valid also for nonuniform hypergraphs.

For ordinary graphs, Bondy \cite{Bondy} proved that a Hamiltonian graph on $n$ vertices with at
least $n^2/4$ edges is pancyclic unless it is $K_{n/2,n/2}$. Hendry's cycle extension theorem
\cite{Hendry} implies vertex-pancyclicity when $\delta(G)\ge(n+1)/2$ (see also \cite{RSTV}).
Williamson \cite{Williamson} proved that $\delta(G)\ge(n+2)/2$ implies panconnectedness.

\subsection*{Terminology}
All hypergraphs are finite and simple: edges are distinct sets, but may contain one another.
An $r$-graph is a hypergraph whose edges all have size $r$.
Write $\delta(H)=\min_{v\in V(H)}d_H(v)$, where $d_H(v)$ is the number of edges containing $v$.

A \emph{Berge path} of length $m$ is an alternating sequence
\[
v_0,e_1,v_1,\ldots,e_m,v_m,\qquad \{v_{i-1},v_i\}\subseteq e_i\quad(1\le i\le m),
\]
with distinct base vertices $v_0,\ldots,v_m$ and distinct supporting edges $e_1,\ldots,e_m$.
It is a Berge $(x,y)$-path if $v_0=x$ and $v_m=y$. A \emph{Berge cycle} of length $m\ge2$
is defined similarly, with $v_m=v_0$, distinct $v_0,\ldots,v_{m-1}$ and distinct supporting edges. For a path or cycle $P$,
write $V(P)$ and $E(P)$ for its sets of base vertices and supporting edges, respectively.
It is Hamilton if $V(P)=V(H)$. A Berge cycle through $v$ has $v$ as a base vertex.

An $n$-vertex hypergraph is \emph{Berge pancyclic} if it has Berge cycles of every length from $2$
to $n$. It is \emph{Berge vertex-pancyclic} if each vertex lies on a Berge cycle of every length from $3$
to $n$. The distance between two vertices is the minimum length of a Berge path joining them,
or infinity if no such path exists. Following the graph terminology of Alavi and Williamson \cite{AW},
we call $H$ \emph{Berge panconnected} if it is connected and each pair of distinct vertices is joined by
Berge paths of every length from their distance to $n-1$. It is \emph{Berge Hamilton-connected} if
every such pair is joined by a Berge Hamilton path.

\subsection*{Previous results and the role of the supporting edges}
Kostochka, Luo and McCourt \cite{KLMcycles} determined the sharp minimum degree threshold for
Berge Hamiltonicity. For $3\le r<n$, it is
\[
\begin{cases}
\displaystyle\binom{\lfloor(n-1)/2\rfloor}{r-1}+1,&2r<n,\\[3pt]
r,&2r\ge n.
\end{cases}
\]
For sufficiently large $n$, Bailey, Li and Luo \cite{BLL} and Bailey, Hollars, Li and Luo
\cite{BHLL} showed that the same thresholds guarantee Berge cycles of lengths $3,\ldots,n$;
\cite{BHLL} also includes length two.
Kostochka, Luo and McCourt \cite{KLMpaths} also obtained sharp degree conditions for Berge Hamilton-connectedness.
For nonuniform hypergraphs, see F\"uredi, Kostochka and Luo \cite{FKL} on long Berge cycles
and Lu and Wang \cite{LW} on cycles of prescribed lengths in covering hypergraphs with edges of size at most three.

Bailey, Hollars, Li and Luo \cite[Question~2]{BHLL} asked for which $r=r(n)$
Berge Hamiltonicity implies Berge pancyclicity for all sufficiently large $n$. Given a Berge Hamilton cycle $C$, put
\[
H_C=(V(H),E(C)).
\]
The incidence graph $G$ of $H_C$ is Hamiltonian, with parts $X=V(H)$ and $Y=E(C)$,
both of size $n$. A Berge cycle of length $\ell$ corresponds to a cycle of length $2\ell$ in $G$,
and a Berge path of length $\ell$ corresponds to a path of length $2\ell$ with endpoints in $X$.
If $H$ is an $r$-graph, then $|E(G)|=nr$.

As observed in \cite{BHLL}, Entringer and Schmeichel's bipancyclicity theorem \cite{ES}
for Hamiltonian bipartite graphs of order $2n$ with more than $n^2/2$ edges
answers Question~2 for $n<2r$. We strengthen this conclusion for $3\le r<n<2r$:
$H_C$ is Berge vertex-pancyclic and Berge panconnected, in addition to being Berge pancyclic.
At $n=2r\ge6$, \cite[Theorem~9]{BHLL} guarantees Berge pancyclicity when $E(H)\setminus E(C)\ne\varnothing$.
We remove this extra-edge hypothesis and obtain both Berge pancyclicity and Berge vertex-pancyclicity
of $H_C$, thus answering Question~2 at $r=n/2$. In contrast, at $r=\lfloor(n-1)/2\rfloor$,
Shin \cite[Theorem~1.2]{Shin} proved that $E(C)$ together with any one additional edge suffices
for Berge pancyclicity when $n$ is sufficiently large, answering Question~1 of \cite{BHLL}.

\subsection*{Comparison with results on bipartite graphs}
Let $G$ be Hamiltonian bipartite with parts $X,Y$ of size $n$ and let $C_G$ be a Hamilton cycle.
Amar \cite{Amar} obtained bipancyclicity, apart from two specified exceptions, under the condition
\[
d(y_1)+d(y_2)\ge n+1
\quad\text{for some }y_1,y_2\in Y\text{ with }\operatorname{dist}_{C_G}(y_1,y_2)=2.
\]
Zhang \cite{Zhang} obtained bipancyclicity for $n\ge4$ if, for some $x\in X$,
\[
d(x)+d(y)\ge n+1\qquad(y\in Y\setminus N_G(x)).
\]
Schmeichel and Mitchem \cite{SM} obtained bipancyclicity under Chv\'atal's degree condition for $n\ge4$.
Adamus \cite{Adamus} showed that if $n>4$ and
$d(v)=n/2$ for all $v\in X\cup Y$, then $G$ has a cycle of length $2n-2$;
$G$ is bipancyclic if such a cycle omits two adjacent vertices.
For a 2-connected balanced bipartite graph with $n\ge3$, Wang and Zhou \cite{WangZhou}
proved Hamiltonicity and, with one exception, bipancyclicity under
\[
d(u)+d(w)\ge n+1
\qquad(\operatorname{dist}_G(u,w)=2).
\]
Hu and Sun \cite{HuSun} obtained bipancyclicity of Hamiltonian balanced bipartite graphs
when $\delta(G)\ge n/3+4$.

These results do not prescribe a vertex of the cycle. For comparison, the vertex-bipancyclicity
result of Hu, Li, Li and Xu \cite{HLLX}, specialized to identical layers with $n\ge4$, gives
vertex-bipancyclicity under $\delta(G)\ge(n+1)/2$. Du, Faudree, Lehel and Yoshimoto \cite{DFLY} proved bipanconnectedness under
$\delta(G)\ge n/2+1$, allowing endpoints in either part.

Beyond Hamiltonicity, our hypotheses concern only $Y$. For $n\ge5$, our cycle theorem requires
\[
\begin{aligned}
N_G(u)&\ne N_G(w),\\
d(u)+d(w)&\ge n
\end{aligned}
\qquad(u,w\in Y,\ u\ne w).
\]
Summing the degree inequalities gives
\[
(n-1)|E(G)|=\sum_{\{u,w\}\in\binom{Y}{2}}\bigl(d(u)+d(w)\bigr)
\ge n\binom n2,
\qquad |E(G)|\ge\frac{n^2}{2}.
\]
Equality implies $d(u)=n/2$ for all $u\in Y$, but need not imply regularity on $X$.
Thus the strict edge-count theorem \cite{ES} does not cover this boundary.
The distinct-neighborhood condition corresponds to simplicity of $H_C$. Our results prescribe
vertices in $X$ with no minimum degree assumption on $X$ beyond Hamiltonicity.
For example, take $r\ge4$,
$n\in\{2r-1,2r\}$ and
the cyclic order $v_0,v_1,\ldots,v_{n-1},v_0$. On the cyclically ordered set
$\{v_1,\ldots,v_{n-1}\}$, take the $r$-element consecutive intervals starting at
$v_i$ for $1\le i\le n-2$, and add the two edges
\[
\{v_0,v_1,\ldots,v_{r-1}\},\qquad
\{v_0,v_{n-r+1},\ldots,v_{n-1}\}.
\]
These $n$ distinct edges support $C$. For their incidence graph $G$,
\[
\sigma(C)=2r\ge n,\qquad d_{H_C}(v_0)=\delta(G)=2<r-1.
\]
The example violates the degree conditions of \cite{HuSun,HLLX,DFLY} and, when $n<2r$,
that of \cite{KLMpaths}. At $n=2r$, $|E(G)|=n^2/2$ and $G$ is not regular, so neither
\cite{ES} nor \cite{Adamus} applies. Prescribing one base vertex also differs from specifying
the entire base vertex set as in \cite{KLLZ,KLZ}.

\subsection*{Main results}
For a Berge path or cycle $P$ with at least two supporting edges, put
\[
\sigma(P)=\min_{\substack{e,f\in E(P)\\e\ne f}}\bigl(|e|+|f|\bigr).
\]
Here sizes are taken in the ambient hypergraph, even when $P$ does not span it.

\begin{theorem}[Berge vertex-pancyclicity]\label{thm:cycles}
Let $C$ be a Berge Hamilton cycle in a simple hypergraph $H$ on $n\ge4$ vertices.
If $\sigma(C)\ge\max\{n,5\}$, then for each $v\in V(H)$ and each integer $3\le\ell\le n$,
$H_C$ contains a Berge cycle of length $\ell$ through $v$.
\end{theorem}

Under the same hypothesis, $H_C$ also contains a Berge cycle of length two
(Section~\ref{sec:triangles}), though even one base vertex cannot in general be prescribed.

\begin{theorem}[Berge panconnectedness]\label{thm:paths}
Let $C$ be a Berge Hamilton cycle in a simple hypergraph $H$ on $n\ge4$ vertices.
Suppose that
\[
\sigma(C)\ge n+1,\qquad\text{or}\qquad n\ge7\text{ is odd and }\sigma(C)\ge n.
\]
For any distinct $x,y\in V(H)$ and each integer $3\le\ell\le n-1$,
$H_C$ contains a Berge $(x,y)$-path of length $\ell$.
If $n\ne7$ or $\sigma(C)\ge n+1$, the conclusion also holds for $\ell=2$,
and both $H_C$ and $H$ are Berge panconnected.
\end{theorem}

Section~\ref{sec:sharp} shows that both size-sum bounds are sharp for every $n\ge4$.
For $n=3$, the given cycle supplies a triangle and a path of length two between any two vertices,
but need not yield a Berge two-cycle.

In incidence-graph terms, let $G$ be a Hamiltonian bipartite graph with parts $X,Y$ of size $n\ge4$,
and suppose that the vertices of $Y$ have pairwise distinct neighborhoods.
Take these neighborhoods as the edges on $X$. The parameter $\sigma(C)$ is then
\[
\sigma(C)=\min_{\substack{u,w\in Y\\ u\ne w}}(d(u)+d(w)).
\]
Under the hypothesis of Theorem~\ref{thm:cycles}, $G$ contains a four-cycle, and for every
$x\in X$ and $3\le\ell\le n$ there exists a cycle $Q$ in $G$ satisfying
\[
x\in V(Q),\qquad |E(Q)|=2\ell.
\]
Under the hypothesis of Theorem~\ref{thm:paths}, for every distinct $x,y\in X$ and
$3\le\ell\le n-1$ there exists an $(x,y)$-path $Q$ in $G$ satisfying
\[
|E(Q)|=2\ell.
\]
It also holds for $\ell=2$ under the additional condition in Theorem~\ref{thm:paths}.
The prescribed vertices are in $X$, not $Y$.

\begin{corollary}[$r$-graphs]\label{cor:uniform}
Let $C$ be a Berge Hamilton cycle in an $r$-graph $H$ on $n$ vertices, where $3\le r<n$.
If $2r\ge n$, then $H_C$ and $H$ are Berge vertex-pancyclic.
If $2r>n$, both are also Berge panconnected and hence Berge Hamilton-connected.
\end{corollary}

Here $\sigma(C)=2r$, so the odd-order equality case does not arise.
Theorem~\ref{thm:cycles} and the two-cycle argument also give Berge pancyclicity of $H_C$ when $n\le2r$.
Section~\ref{sec:sharp} shows that Hamilton-connectedness may fail at $n=2r$ and that vertex-pancyclicity
may fail for $3\le r<n/2$. The latter examples do not settle ordinary pancyclicity.

\begin{theorem}[Path shortening]\label{thm:shorten}
Let $P$ be a Berge $(x,y)$-path of length $m\ge4$ in a simple hypergraph on $n$ vertices.
If $\sigma(P)\ge n+1$, then there is a Berge $(x,y)$-path $P'$ of length $m-1$
with $E(P')\subseteq E(P)$. If $P$ is spanning and $n\ge7$ is odd, the bound
$\sigma(P)\ge n$ suffices. The internal base vertices may change.
\end{theorem}

Unlike Theorem~\ref{thm:paths}, Theorem~\ref{thm:shorten} does not require a Berge Hamilton cycle.

\begin{corollary}[Minimum degree]\label{cor:pan-degree}
Let $H$ be an $r$-graph on $n$ vertices, where $3\le r<n$. If $2r\ge n$ and $\delta(H)\ge r$,
then $H$ is Berge vertex-pancyclic. If $n\ge6$, $2r>n$ and $\delta(H)\ge r-1$,
then $H$ is Berge panconnected. Both minimum degree bounds are sharp.
\end{corollary}

For a system $\cH=(H_1,\ldots,H_n)$ on a common set of $n$ vertices, a Berge cycle
or path $P$ in the union is \emph{rainbow} if there is an injection
$\varphi:E(P)\to\{1,\ldots,n\}$ such that $e\in E(H_{\varphi(e)})$ for all $e\in E(P)$.
Supporting edges must be distinct as sets, even when layers coincide. Rainbow Berge pancyclicity,
vertex-pancyclicity and panconnectedness require rainbow witnesses in the corresponding
definitions, with connectivity and distances measured in the union.

\begin{corollary}[Rainbow minimum degree]\label{cor:rainbow-degree}
Let $\cH=(H_1,\ldots,H_n)$ be a system of $r$-graphs on the same $n$ vertices, with
$3\le r<n\le2r$ and $\delta(H_i)\ge r$ for each $i$.
Then $\cH$ is rainbow Berge pancyclic and rainbow Berge vertex-pancyclic,
and the bound $r$ for both conclusions is sharp. If $2r>n$, the system is also rainbow Berge panconnected,
with rainbow paths of every length from $2$ to $n-1$ between each pair of distinct vertices.
All the required cycles and all the required paths of length at least two can be chosen
from a single rainbow Berge Hamilton cycle, retaining its colors.
\end{corollary}

\subsection*{Proof strategy}
The proofs rely on shortening a cycle or path by one edge. Failure of shortening gives
upper bounds on the sums of adjacent trace sizes and lower bounds at distance two;
Section~\ref{sec:prelim} extracts their equality cases. Sections~\ref{sec:cycles} and \ref{sec:triangles}
treat cycles and triangles. The path-joining lemma in Section~\ref{sec:pairs} is used in
Section~\ref{sec:mainproof} to shorten paths and construct Hamilton paths with prescribed endpoints.
For odd $n$ and $\sigma(C)=n$, we obtain length $n-2$ separately and then avoid the unique
small edge. Section~\ref{sec:sharp} gives the applications and sharpness examples.

\section{Two trace estimates and their equality cases}\label{sec:prelim}
The trace of $e$ on $X$ is $e\cap X$. The following numerical lemma gives the equality
cases common to the cycle and path shortening arguments.

\begin{lemma}\label{lem:four}
Let $s\ge4$ and $c$ be integers. Suppose that integers $a_1,\ldots,a_s$ satisfy
\[
a_i+a_{i+1}\le c\quad(1\le i<s),\qquad a_i+a_{i+2}\ge c\quad(1\le i\le s-2).
\]
For $1\le i\le s-3$,
\[
a_i+a_{i+2}=a_{i+1}+a_{i+3}=a_i+a_{i+1}=a_{i+2}+a_{i+3}=c.
\]
In particular,
\[
(a_i,a_{i+1},a_{i+2},a_{i+3})=(c-b,b,b,c-b)
\quad\text{for some integer }b\le c/2.
\]
If $s\ge5$, then $c$ is even and every term is $c/2$.
\end{lemma}

\begin{proof}
For $1\le i\le s-3$,
\[
2c\le(a_i+a_{i+2})+(a_{i+1}+a_{i+3})
=(a_i+a_{i+1})+(a_{i+2}+a_{i+3})\le2c.
\]
Equality gives $a_{i+1}=a_{i+2}$, $a_i=a_{i+3}=c-a_{i+1}$ and
$2a_{i+1}\le c$. If $s\ge5$, applying the same conclusion to both four-term subblocks of any five-term block
gives $a_{i+1}+a_{i+2}=c$ for its first index $i$. All five terms equal $c/2$, and such blocks
cover the sequence.
\end{proof}

\begin{lemma}[Reordering]\label{lem:switch}
Let $z_1,\ldots,z_k$ be distinct vertices, $k\ge3$, and set $S=\{z_1,\ldots,z_k\}$.
Let $f,g$ be distinct edges with $z_1\in f$ and $z_k\in g$.
In each of the following settings, each specified $e_i$ contains $z_i,z_{i+1}$,
and all specified edges, including $f,g$, are pairwise distinct.
\begin{enumerate}[label=(\roman*)]
\item There is an $e_i$ for every $1\le i<k$. No Berge cycle with base vertex set $S$
uses only edges from $\{f,g,e_1,\ldots,e_{k-1}\}$.
\item For some $1\le s<k$, there is an $e_i$ for each $1\le i<k$ except $i=s$.
No Berge $(z_s,z_{s+1})$-path with base vertex set $S$ uses only edges from
$\{f,g\}\cup\{e_i:1\le i<k,\ i\ne s\}$.
\end{enumerate}
In either setting, $z_k\notin f$ and $z_1\notin g$. At every position $i$ with an $e_i$,
the incidences $z_{i+1}\in f$ and $z_i\in g$ cannot both hold.
\end{lemma}

\begin{proof}
An edge among $f,g$ containing both $z_1,z_k$ closes the chain in (i) or joins the two chains
in (ii). This gives both exclusions.

Suppose both incidences hold at position $i$. The exclusions give $2\le i\le k-2$.
Omit $e_i$. In (i), use $g$ from $z_i$ to $z_k$, traverse the chain backwards to $z_{i+1}$,
and use $f$ to return to $z_1$. The chain from $z_1$ to $z_i$ completes the cycle.
In (ii), use the following orders, where each run of consecutive indices follows its original
chain in the indicated direction:
\[
\begin{array}{ll}
i<s: &z_s,\ldots,z_{i+1},z_1,\ldots,z_i,z_k,\ldots,z_{s+1},\\
i>s: &z_s,\ldots,z_1,z_{i+1},\ldots,z_k,z_i,\ldots,z_{s+1}.
\end{array}
\]
A run with equal endpoints is a single vertex. The two joins use $f$ between
$z_1,z_{i+1}$ and $g$ between $z_i,z_k$. The runs partition $S$, and their supports are
distinct from each other and from $f,g$. We have used $k$ of the $k+1$ available edges
in (i), or $k-1$ of the $k$ available edges in (ii), a contradiction.
\end{proof}

For $X,e,f\subseteq V$ with $|V|=n$ and $(e\cap f)\setminus X=\varnothing$, we have
\begin{equation}\label{eq:outside}
|e\cap X|+|f\cap X|\ge |X|+|e|+|f|-n.
\end{equation}
Indeed, the left side equals $|e|+|f|-|(e\cup f)\setminus X|$.
Equality holds precisely when $e\setminus X$ and $f\setminus X$ together cover $V\setminus X$.

\section{Shortening Berge cycles}\label{sec:cycles}

\begin{proposition}[Cycle shortening]\label{prop:cycle-shorten}
Let $C$ be a Berge cycle of length $m\ge5$ in a simple hypergraph $H$ on $n$ vertices,
with $\sigma(C)\ge n$. For each $v\in V(C)$ there is a Berge cycle $C'$ of length $m-1$
with $v\in V(C')$ and $E(C')\subseteq E(C)$.
\end{proposition}

\begin{proof}
Suppose no such cycle exists. Write
\[
C=x_0,e_0,x_1,e_1,\ldots,x_{m-1},e_{m-1},x_0,\qquad x_0=v.
\]
Read subscripts modulo $m$. Put $X=V(C)$, $Y=V(H)\setminus X$ and $a_i=|e_i\cap X|$.
The following index ranges ensure that $x_0$ is retained.

\smallskip\noindent\textbf{Edges two positions apart.}
For $0\le i\le m-3$, a vertex $z\in e_i\cap e_{i+2}\cap Y$ would allow us to replace
the three steps from $x_i$ to $x_{i+3}$ by $x_i,e_i,z,e_{i+2},x_{i+3}$.
This drops $x_{i+1},x_{i+2}$ and adds one new base vertex. Hence \eqref{eq:outside} gives
\begin{equation}\label{eq:cyclelower}
e_i\cap e_{i+2}\cap Y=\varnothing,\qquad a_i+a_{i+2}\ge m+|e_i|+|e_{i+2}|-n\ge m.
\end{equation}

\smallskip\noindent\textbf{Adjacent edges.}
For $0\le i\le m-2$ omit $x_{i+1}$ and apply Lemma~\ref{lem:switch}(i) with
\[
(z_1,\ldots,z_{m-1})=(x_{i+2},x_{i+3},\ldots,x_i),\quad f=e_{i+1},\quad g=e_i.
\]
The remaining edges support the chain on $S=X\setminus\{x_{i+1}\}$.
Since $x_0\in S$, any cycle on $S$ using these supports is forbidden by assumption.
The two exclusions give
\begin{equation}\label{eq:exclude}
x_{i-1}\notin e_i\quad(1\le i\le m-1),\qquad
x_{i+2}\notin e_i\quad(0\le i\le m-2).
\end{equation}
Define the sets of offsets
\[
D=\{3,\ldots,m-2\},\qquad B_i=\{t\in D:x_{i+t}\in e_i\}.
\]
If $t\in B_i\cap B_{i+1}$, then $x_{i+t}\in g$ and $x_{i+t+1}\in f$.
The edge $e_{i+t}$ supports this pair on the chain, contradicting Lemma~\ref{lem:switch}(i).
Thus $B_i\cap B_{i+1}=\varnothing$ for $0\le i\le m-2$.

The four vertices outside the offset range are $x_{i-1},x_i,x_{i+1},x_{i+2}$.
The middle two belong to $e_i$. By \eqref{eq:exclude}, the outer two are both excluded for
interior indices, and at least one is excluded at either end. Hence
\begin{equation}\label{eq:Bcount}
|B_i|=a_i-2\quad(1\le i\le m-2),\qquad |B_i|\ge a_i-3\quad(i=0,m-1).
\end{equation}
$|B_i|+|B_{i+1}|\le |D|=m-4$ gives
\begin{align}
a_i+a_{i+1}&\le m\qquad(1\le i\le m-3),\label{eq:cycleupper}\\
a_0+a_1&\le m+1,\qquad a_{m-2}+a_{m-1}\le m+1.\label{eq:endupper}
\end{align}

\smallskip\noindent\textbf{Case 1. $m\ge6$.}
Apply Lemma~\ref{lem:four} to $a_1,\ldots,a_{m-2}$ with $c=m$,
using \eqref{eq:cyclelower} and \eqref{eq:cycleupper}.
For $m\ge7$ all these terms equal $m/2$. For $m=6$ we obtain
\[
(a_1,a_2,a_3,a_4)=(6-b,b,b,6-b),\qquad b\le3.
\]
Since $a_0+a_2\ge6$ and $a_0+a_1\le7$, we have $6-b\le a_0\le1+b$.
Thus $2b\ge5$ and integrality forces $b=3$.

In either case $m$ is even and \eqref{eq:Bcount} gives $|B_j|=(m-4)/2$
for $1\le j\le m-2$. Consecutive sets are disjoint and have size $|D|/2$. Thus
\[
B_{j+1}=D\setminus B_j\quad(1\le j\le m-3),\qquad
B_{j+2}=B_j\quad(1\le j\le m-4).
\]
As $4\in D$, exactly one of $B_1,B_2$ contains $4$. Let $i$ be its index.
Then $x_{i+4}\in e_i$ and $B_{i+2}=B_i$.

If $m-2\in B_{i+2}$, then $x_i\in e_{i+2}$. Starting at $x_i$, follow $C$ in decreasing index order for
$m-4$ steps to $x_{i+4}$. Close this arc with
\[
x_{i+4},e_i,x_{i+1},e_{i+1},x_{i+2},e_{i+2},x_i.
\]
The first and last edges of this arc are $e_{i-1}$ and $e_{i+4}$, respectively.
The resulting cycle omits exactly $x_{i+3}$ and $e_{i+3}$, and $i+3\le5<m$.

If $m-2\notin B_{i+2}$, then $m\ge8$, since for $m=6$ we chose $4\in B_i=B_{i+2}$.
Both $B_{i+1}$ and $B_{i+3}$ now contain $m-2$, so
\[
x_{i-1}\in e_{i+1},\qquad x_{i+1}\in e_{i+3}.
\]
Start with $x_{i+1},e_i,x_{i+4}$, follow $C$ forward for $m-5$ steps to $x_{i-1}$, and finish with
\[
x_{i-1},e_{i+1},x_{i+2},e_{i+2},x_{i+3},e_{i+3},x_{i+1}.
\]
This cycle omits exactly $x_i$ and $e_{i-1}$. Since $i\in\{1,2\}$ it retains $x_0$.
Both constructions contradict the assumption.

\smallskip\noindent\textbf{Case 2. $m=5$.}
By \eqref{eq:cyclelower} and \eqref{eq:cycleupper},
\[
5+2a_2\le a_1+2a_2+a_3\le10.
\]
Thus $2\le a_2\le5/2$, so $a_2=2$. Applying \eqref{eq:cyclelower} at $i=0,2$ gives
$a_0,a_4\ge3$.

We first exclude $x_3\in e_0$. If it held, then $x_1\in e_4$ would give the four-cycle
\[
x_0,e_4,x_1,e_1,x_2,e_2,x_3,e_0,x_0.
\]
Hence $x_1\notin e_4$. Also $x_3\notin e_4$ by \eqref{eq:exclude}.
Since $a_4\ge3$, we have $x_2\in e_4$. Thus $3\in B_0\cap B_4$,
since $4+3\equiv2\pmod5$. Now $D=\{3\}$, and disjointness for $B_0,B_1$ and for
$B_3,B_4$ forces $B_1=B_3=\varnothing$. By \eqref{eq:Bcount},
$a_1+a_3=4$, contradicting \eqref{eq:cyclelower}. Hence $x_3\notin e_0$.

Reverse the cycle about $x_0$, so $x'_j=x_{-j}$ and $e'_j=e_{-j-1}$.
The exclusion $x'_3\notin e'_0$ gives $x_2\notin e_4$. Consequently $B_0=B_4=\varnothing$,
and \eqref{eq:Bcount} yields $a_0=a_4=3$. Using \eqref{eq:exclude} again, we obtain
\[
e_0\cap X=e_4\cap X=\{x_0,x_1,x_4\}.
\]
For $j=0,4$,
\[
5=a_j+a_2\ge5+|e_j|+|e_2|-n\ge5.
\]
Both pairs attain equality in \eqref{eq:outside}, so $e_0\cap Y=e_4\cap Y=Y\setminus e_2$.
Hence $e_0=e_4$, contrary to the distinctness of the supports.
\end{proof}

\section{Berge triangles}\label{sec:triangles}

Proposition~\ref{prop:cycle-shorten} stops at length four.
At equality, the edges of a four-cycle need not support a triangle.

\begin{lemma}\label{lem:root-triangle}
Let $H$ be a simple hypergraph on $n$ vertices with $|e|+|f|\ge n$ for all distinct edges $e,f$.
Suppose that no Berge triangle passes through $v$. Fix distinct edges $e,g$ containing $v$
and a vertex $u\in e\setminus\{v\}$. At most one edge $f$ contains $u$ and omits $v$.
If it exists, then
\[
f=\begin{cases}
V(H)\setminus g,& u\notin g,\\
(V(H)\setminus(e\cup g))\cup\{u\},&u\in g.
\end{cases}
\]
Moreover, $|f|+|g|=n$ or $|f|+|e|=n$. In particular, no such $f$ exists if all pair sums exceed $n$.
\end{lemma}

\begin{proof}
For any $w\in(f\cap g)\setminus\{u\}$, the sequence $v,e,u,f,w,g,v$ would be a triangle.
Hence $f\cap g\subseteq\{u\}$. If $u\notin g$, disjointness and $|f|+|g|\ge n$ force
$f=V(H)\setminus g$.

If $u\in g$, interchange $g,e$ to get $f\cap e\subseteq\{u\}$ as well.
Thus $f$ is contained in the second displayed set.
Since $e,g$ are distinct, $|e\cup g|\ge\min\{|e|,|g|\}+1$. Hence
\[
n-\min\{|e|,|g|\}\le |f|\le n-|e\cup g|+1\le n-\min\{|e|,|g|\}.
\]
The formulas give the asserted equality and, by simplicity, uniqueness.
\end{proof}

\begin{proposition}\label{prop:four-triangle}
Let $C$ be a Berge four-cycle in a simple hypergraph $H$ on $n$ vertices with $\sigma(C)>n$.
For each $v\in V(C)$ there is a Berge triangle $T$ through $v$ with $E(T)\subseteq E(C)$.
\end{proposition}

\begin{proof}
Write $C=v,e_1,u,e_2,w,e_3,z,e_4,v$. If $v\in e_2$, take $v,e_2,w,e_3,z,e_4,v$.
Otherwise, in the absence of a triangle through $v$, Lemma~\ref{lem:root-triangle}
applied to $(V(H),E(C))$ with $e_1,e_4,u$ rules out $e_2$.
\end{proof}

For the boundary case, let $n=2r$ with $r\ge3$, and partition the vertices into
$A,B,\{v\},\{w\}$ with $|A|=|B|=r-1$. The edges
\[
A\cup\{v\},\quad A\cup\{w\},\quad B\cup\{w\},\quad B\cup\{v\}
\]
support the cyclic order $v,u,w,z$ for $u\in A$, $z\in B$.
Any three edges contain a disjoint pair, so they cannot support a triangle.

\begin{proof}[Proof of Theorem~\ref{thm:cycles}]
Fix $v$. Starting with $C_n=C$, apply Proposition~\ref{prop:cycle-shorten} for
$j=n,n-1,\ldots,5$ to obtain cycles $C_{j-1}$ through $v$ with $E(C_{j-1})\subseteq E(C_j)$.
At each step $\sigma(C_{j-1})\ge\sigma(C_j)$. This gives all lengths $4,\ldots,n$.
If $\sigma(C)>n$, apply Proposition~\ref{prop:four-triangle} to $C_4$.

Suppose now that $\sigma(C)=n$, so $n\ge5$. The example shows why we return to $E(C)$. Suppose $H_C$ has no Berge triangle through $v$.

\smallskip\noindent\textbf{Case 1. All supports have size at least three.}
Let $e,g$ be the two edges used at $v$ on $C$. They are distinct, so $(e\cup g)\setminus\{v\}$
has at least three vertices. Choose $u$ there different from both cyclic neighbors of $v$,
interchanging $e,g$ so that $u\in e$. The two edges used at $u$ on $C$ are distinct from $e,g$.
By Lemma~\ref{lem:root-triangle} at least one contains $v$. Thus at least three edges contain $v$.

Some edge $f$ must omit $v$. Indeed, if all contain $v$, the first three supports
$f_1,f_2,f_3$ of $C$ starting at $v$, with first two successors $u_1,u_2$, give the triangle
$v,f_1,u_1,f_2,u_2,f_3,v$.
By the size-sum hypothesis and simplicity, at most one edge is disjoint from $f$: its complement.
Choose three distinct edges $e_1,e_2,e_3$ containing $v$ so that $e_1,e_2$ meet $f$.

Distinct representatives $z_i\in e_i\cap f$ for $i=1,2$ would give
$v,e_1,z_1,f,z_2,e_2,v$. Therefore the two nonempty intersections coincide in a singleton,
and using $e_3$ in place of $e_2$ also gives
\[
e_1\cap f=e_2\cap f=\{z\},\qquad e_3\cap f\subseteq\{z\}.
\]
The distinct sets $e_1\setminus f$ and $e_2\setminus f$ each miss at most one vertex
of $V(H)\setminus f$, since $|e_i|\ge n-|f|$.
They cannot miss the same vertex, so their union is $V(H)\setminus f$.
As $|e_3|\ge3$, choose $w\in e_3\setminus(f\cup\{v\})$.
After relabeling, $w\in e_1$. Now $v,e_2,z,e_1,w,e_3,v$ is a triangle, a contradiction.

\smallskip\noindent\textbf{Case 2. A support $e^*=\{x,y\}$ has size two.}
Two such edges would have size sum $4<n$. Every remaining edge has size at least $n-2$,
and $2(n-2)>n$. Deleting $e^*$ from $C$ leaves a Hamilton $(x,y)$-path $Q$
whose edges satisfy the strict hypothesis of Lemma~\ref{lem:root-triangle}.

If two edges $e,g$ of $Q$ contain $v$, then every edge of $Q$ contains $v$.
Indeed, any edge $f$ of $Q$ omitting $v$ would meet $e$ at some $u\ne v$ by the strict bound.
Lemma~\ref{lem:root-triangle} with $e,g,u$ rules this out.
If $v$ is an endpoint, start $Q$ there and use its first three edges to close a triangle
through its first two internal vertices. Otherwise, with $e,f$ now the first and last edges
of $Q$ from $x$ to $y$, use $v,e,x,e^*,y,f,v$.

Since $Q$ spans and an internal base vertex uses two edges, exactly one edge of $Q$ contains $v$
and $v$ is an endpoint. Relabel the other endpoint $x$, so $e^*=\{v,x\}$.
Orient $Q$ from $v$ to $x$ and call its first and last edges $e,f$.
Since $v\notin f$, any $z\in(e\cap f)\setminus\{x\}$ would give $v,e,z,f,x,e^*,v$. Thus
\[
n-4\le |e|+|f|-n\le |e\cap f|\le1.
\]
It follows that $n=5$, $|e|=|f|=3$, $e\cap f=\{x\}$ and $e\cup f=V(H)$.
Write
\[
Q=v,e,w,g_1,z,g_2,u,f,x.
\]
Then $e=\{v,x,w\}$ and $f=\{x,u,z\}$. Both $g_1,g_2$ avoid $v$, and neither contains both $x,w$,
since those two vertices would close a triangle with $e,e^*$. As $z,w\in g_1$ and $|g_1|\ge3$,
we get $g_1=\{u,z,w\}$. Since $u,z\in g_2$ and $|g_2|\ge3$, we must have $g_2=f$ or $g_2=g_1$, a contradiction.
\end{proof}

\smallskip\noindent\textbf{Length two.}
Under Theorem~\ref{thm:cycles}, each of the $n$ edges occurs in $n-1$ unordered pairs, so
\[
(n-1)\sum_{e\in E(C)} |e|\ge n\binom n2.
\]
Every support has size at least two and at most one has size two, since $\sigma(C)\ge5$.
As $\binom s2\ge s$ for $s\ge3$, we obtain
\[
\sum_{e\in E(C)}\binom{|e|}{2}\ge\sum_{e\in E(C)}|e|-1
\ge n^2/2-1>\binom n2.
\]
Two distinct edges therefore contain a common vertex pair, giving a Berge two-cycle.
The edges $\{v,u,w\},\{u,w,x\},\{w,x,y\},\{u,x,y\},\{v,x,y\}$ in order support the
Hamilton cycle with base order $v,u,w,x,y,v$ and $\sigma(C)=6$.
Only two edges contain $v$, and they meet only at $v$.
Thus even $\sigma(C)=n+1$ need not yield a two-cycle through a prescribed vertex.

\section{Joining two paths}\label{sec:pairs}
The terminal edge of an incidence path ending at an edge-node is its final edge.
We allow the last two edges to exchange positions when the base vertex order is preserved.

\begin{lemma}\label{lem:terminalcount}
Let $H=(V,\cF)$ have $|\cF|=k\ge3$. Suppose its incidence graph contains two vertex-disjoint paths
\[
P=u_1,e_1,\ldots,u_s,e_s,\qquad Q=v_1,f_1,\ldots,v_t,f_t,\qquad s,t\ge1,\quad s+t=k.
\]
Put $x=u_1$, $y=v_1$ and $S=\{u_1,\ldots,u_s,v_1,\ldots,v_t\}$. Define
\[
\cF_P=\begin{cases}
\{e_{s-1},e_s\},&s\ge2,\ u_{s-1}\in e_s,\\
\{e_s\},&\text{otherwise},
\end{cases}
\quad
\cF_Q=\begin{cases}
\{f_{t-1},f_t\},&t\ge2,\ v_{t-1}\in f_t,\\
\{f_t\},&\text{otherwise}.
\end{cases}
\]
Set $b=|\cF_P|-1$, $c=|\cF_Q|-1$,
$A=\bigcup_{e\in\cF_P}e$ and $B=\bigcup_{f\in\cF_Q}f$.
If $H$ has no Berge $(x,y)$-path of length $k-1$, then
\begin{align}
u_s&\notin B,\qquad v_t\notin A,\label{eq:terminalexclude}\\
|A\cap S|+|B\cap S|&\le k+b+c.\label{eq:terminalbound}
\end{align}
If $b=c=0$ and \eqref{eq:terminalbound} is tight, then $x\in f_t$ whenever $s\ge2$,
and $y\in e_s$ whenever $t\ge2$.
\end{lemma}

\begin{proof}
If $b=1$, both $e_{s-1}$ and $e_s$ contain $u_{s-1},u_s$.
They can exchange positions, as can the last two edges of $Q$ when $c=1$.
We may choose $e\in\cF_P$ and $f\in\cF_Q$ independently as terminal edges.
Apply Lemma~\ref{lem:switch}(ii) with these choices to
\[
(z_1,\ldots,z_k)=(u_s,\ldots,u_1,v_1,\ldots,v_t).
\]
The missing position is $s$. Applying the endpoint exclusions to all choices gives \eqref{eq:terminalexclude}. Let
\[
I=\{i:2\le i\le k-2,\ z_{i+1}\in A\},\qquad J=\{i:2\le i\le k-2,\ z_i\in B\}.
\]
If $i\in I\cap J$ and $i\ne s$, choose $e$ containing $z_{i+1}$ and $f$ containing $z_i$.
After the exchanges, position $i$ still has a support distinct from $e,f$.
This contradicts Lemma~\ref{lem:switch}(ii). Thus
\[
I\cap J\subseteq\{s\},\qquad |I|+|J|\le(k-3)+1=k-2.
\]
Since $z_1\in A\setminus B$ and $z_k\in B\setminus A$, counting the positions gives
\[
|A\cap S|=1+|I|+\ind_{\{z_2\in A\}},\qquad
|B\cap S|=1+|J|+\ind_{\{z_{k-1}\in B\}},
\]
where $\ind$ denotes the indicator. If $s,t\ge2$, the indicators equal $b,c$, respectively.
This gives \eqref{eq:terminalbound} when $s,t\ge2$; equality then gives $I\cap J=\{s\}$. If also $b=c=0$, membership in $I$ gives $y=z_{s+1}\in e_s$,
and membership in $J$ gives $x=z_s\in f_t$.

If $s=1$, then $b=0$, $z_2=y$ and $I\cap J=\varnothing$, so the total is at most
$k-1+\ind_{\{y\in e_s\}}+c\le k+c$. Equality forces $y\in e_s$.
For $t=1$, interchange the paths to obtain $x\in f_t$ in the equality case.
\end{proof}

\begin{corollary}\label{cor:join}
Let $H=(V,\cF)$ be simple, with $|V|=n$, $|\cF|=k\ge3$ and $|e|+|f|\ge n+1$
for distinct $e,f\in\cF$. Suppose that two vertex-disjoint incidence paths start at $x,y$,
respectively, end at edge-nodes, and together contain all $k$ edge-nodes.
Then $H$ has a Berge $(x,y)$-path of length $k$ or $k-1$.
\end{corollary}

\begin{proof}
Use the notation of Lemma~\ref{lem:terminalcount}. For $z\in(A\cap B)\setminus S$,
choose terminal edges containing $z$ and join the paths there, reversing the second path.
This uses all $k$ supports.

Otherwise $(A\cap B)\setminus S=\varnothing$. The families $\cF_P,\cF_Q$ are disjoint.
Since the union of two distinct edges contains more vertices than the smaller edge,
\[
|A|+|B|\ge \min_{e\in\cF_P}|e|+\min_{f\in\cF_Q}|f|+b+c\ge n+1+b+c.
\]
By \eqref{eq:outside},
\[
|A\cap S|+|B\cap S|\ge k+|A|+|B|-n\ge k+1+b+c.
\]
Lemma~\ref{lem:terminalcount} now forces a path of length $k-1$.
\end{proof}

\section{Berge panconnectedness}\label{sec:mainproof}
\subsection{Shortening a path}\label{sec:shorten}

We record the consequences of failure of path shortening without a size-sum hypothesis.
For comparison, the table includes the bounds from Proposition~\ref{prop:cycle-shorten}.
In both cases $a_i=|e_i\cap X|$, where $X$ is the set of base vertices.
The cycle upper bound is for interior pairs only, as in \eqref{eq:cycleupper}.
\[
\begin{array}{lcc}
\hline
 &\text{Upper bound on }a_i+a_{i+1}&\text{Lower bound on }a_i+a_{i+2}\\
\hline
\text{Cycle of length }m&m&m+|e_i|+|e_{i+2}|-n\\
\text{Path of length }m&m+2&m+1+|e_i|+|e_{i+2}|-n\\
\hline
\end{array}
\]

\begin{lemma}[Path traces]\label{lem:traces}
Let $P=v_0,e_1,v_1,\ldots,e_m,v_m$ be a Berge $(x,y)$-path of length $m\ge4$
in an $n$-vertex hypergraph $H$, with $x=v_0$, $y=v_m$.
Suppose no Berge $(x,y)$-path of length $m-1$ uses only edges of $P$.
Set $X=V(P)$, $Y=V(H)\setminus X$, $a_i=|e_i\cap X|$. Then
\begin{align}
a_i+a_{i+1}&\le m+2 &&(1\le i<m),\label{eq:pathupper}\\
a_i+a_{i+2}&\ge m+1+|e_i|+|e_{i+2}|-n &&(1\le i\le m-2),\label{eq:pathlower}\\
e_i\cap e_{i+2}\cap Y&=\varnothing &&(1\le i\le m-2).\label{eq:pathdisjoint}
\end{align}
Whenever equality holds in \eqref{eq:pathupper} at index $i$,
\begin{equation}\label{eq:pathequality}
i\ge2\ \Longrightarrow\ x\in e_{i+1},\qquad
i\le m-2\ \Longrightarrow\ y\in e_i.
\end{equation}
\end{lemma}

\begin{proof}
Delete the vertex-node $v_i$, $1\le i<m$, from the incidence path for $P$.
The two paths, oriented from $x$ and $y$, are
\[
v_0,e_1,\ldots,v_{i-1},e_i\qquad\text{and}\qquad
v_m,e_m,\ldots,v_{i+1},e_{i+1}.
\]
Use Lemma~\ref{lem:terminalcount} on $(V(H),E(P))$ with $k=m$, $s=i$, $t=m-i$
and $S=X\setminus\{v_i\}$. For $i\ge2$ we have $v_{i-2}\notin e_i$, since
$v_{i-2},e_i,v_i$ would bypass $v_{i-1}$. Likewise $v_{i+2}\notin e_{i+1}$ when $i\le m-2$.
Thus $b=c=0$. Both terminal edges contain the deleted vertex, so
\[
(a_i-1)+(a_{i+1}-1)=|e_i\cap S|+|e_{i+1}\cap S|\le m.
\]
This proves \eqref{eq:pathupper}, and the equality clause gives \eqref{eq:pathequality}.

For $1\le i\le m-2$, any $z\in e_i\cap e_{i+2}\cap Y$ would replace the three steps
from $v_{i-1}$ to $v_{i+2}$ by $v_{i-1},e_i,z,e_{i+2},v_{i+2}$.
This proves \eqref{eq:pathdisjoint}. Apply \eqref{eq:outside} with $|X|=m+1$
to obtain \eqref{eq:pathlower}.
\end{proof}

\begin{proof}[Proof of the case $\sigma(P)\ge n+1$ of Theorem~\ref{thm:shorten}]
Suppose shortening is impossible. Use the notation $X,Y,a_i$ of Lemma~\ref{lem:traces}. The lower bound
in \eqref{eq:pathlower} is at least $m+2$, since $\sigma(P)\ge n+1$.
Thus Lemma~\ref{lem:four} applies with $c=m+2$.

\smallskip\noindent\textbf{The common equality case.}
If $m\ge5$, every $a_i=(m+2)/2$. For $m=4$ the possible tuples are $(6-b,b,b,6-b)$, $2\le b\le3$.
When $m\ge5$ or when $m=4$ and $b=3$, equality holds throughout \eqref{eq:pathupper}.
Apply \eqref{eq:pathequality} at $i=1,m-2$ to get $y\in e_1$ and $x\in e_{m-1}$. Hence
\[
x,e_{m-1},v_{m-2},e_{m-2},\ldots,v_1,e_1,y
\]
is a path of length $m-1$, omitting $v_{m-1}$ and $e_m$.

\smallskip\noindent\textbf{The tuple $(4,2,2,4)$.}
If $v_2\in e_1$, use $x,e_1,v_2,e_3,v_3,e_4,y$.
If $v_2\in e_4$, use $x,e_1,v_1,e_2,v_2,e_4,y$. Both are forbidden, so
\[
e_1\cap X=e_4\cap X=X\setminus\{v_2\}.
\]
Set $A_i=e_i\cap Y$. For $i=1,2$,
\[
6=a_i+a_{i+2}\ge5+|e_i|+|e_{i+2}|-n\ge6.
\]
By \eqref{eq:pathdisjoint} and equality in \eqref{eq:outside}, $A_1=Y\setminus A_3$
and $A_4=Y\setminus A_2$. Two further paths are forbidden:
\[
\begin{aligned}
z\in A_1\cap A_2&\Longrightarrow x,e_1,z,e_2,v_1,e_4,y,\\
z\in A_3\cap A_4&\Longrightarrow x,e_1,v_3,e_3,z,e_4,y.
\end{aligned}
\]
The first uses $v_1\in e_4$, the second $v_3\in e_1$. Thus
\[
\begin{aligned}
A_1\cap A_2=\varnothing,\quad A_1=Y\setminus A_3&\Longrightarrow A_2\subseteq A_3,\\
A_3\cap A_4=\varnothing,\quad A_4=Y\setminus A_2&\Longrightarrow A_3\subseteq A_2.
\end{aligned}
\]
Both inclusions are needed for nonuniform edges. Taking complements gives $A_1=A_4$.
The traces on $X$ already agree, so $e_1=e_4$, a contradiction.
\end{proof}

\smallskip\noindent\textbf{Limits of shortening.}
On $\{x,y,u,v,w\}$ the edges $\{x,y,u\},\{u,v,w\},\{x,y,v\}$ support
$x,u,v,y$ in this order, with all pair sums equal to $6$.
A path of length two would need the first and third edges, which meet only in $\{x,y\}$.
Thus $m\ge4$ is necessary.

For $m=4$ take $\{x,y,u,v\}\cup Z$ with $|Z|=3$. The edges
\[
\{x,u,v\},\qquad Z\cup\{u\},\qquad Z\cup\{v\},\qquad\{x,y,u,v\}
\]
support $x,u,z,v,y$ for $z\in Z$, with $\sigma(P)=7=n$.
Only the last edge contains $y$, forcing the first edge at $x$.
The two internal vertices of a three-edge path would have to be $u,v$, since the first
and last edges both avoid $Z$. Neither candidate middle edge contains $u,v$ together.

Even for a spanning path, the odd-order bound $n\ge7$ cannot be reduced to $n=5$:
on $\{v_0,\ldots,v_4\}$ the edges
\[
\{v_0,v_1,v_3\},\quad\{v_1,v_2\},\quad\{v_0,v_2,v_3\},\quad\{v_0,v_3,v_4\}
\]
support the order $v_0,v_1,v_2,v_3,v_4$ and have minimum pair sum $5$.
A three-edge $(v_0,v_4)$-path must end with $v_3,\{v_0,v_3,v_4\},v_4$.
Its first internal vertex is $v_1$ or $v_2$, but each of these choices forces the first
and second supporting edges to coincide.

\subsection{Hamilton paths with prescribed endpoints}

Fix distinct vertices $x,y$ under the hypotheses of Theorem~\ref{thm:paths}.
We first find a Hamilton $(x,y)$-path. For $\sigma(C)>n$, Theorem~\ref{thm:shorten}
then gives all lengths down to three. For $n=2r+1\ge7$ and $\sigma(C)=n$,
a minimizing pair contains an edge $e^*$ of size at most $r$.
It is unique, since two such edges would have size sum at most $2r$. All other edges have size
at least $r+1$. In this case we obtain length $n-2$ separately and find a path of length
at least $n-3$ avoiding $e^*$. The latter path can be shortened repeatedly. Length two is treated separately.

\begin{lemma}\label{lem:hc}
Under the hypotheses of Theorem~\ref{thm:paths}, $H_C$ contains a Berge Hamilton $(x,y)$-path
for every pair of distinct vertices $x,y$.
\end{lemma}

\begin{proof}
Suppose there is no such path for fixed $x,y$. Call a pair of paths in the incidence graph
of $H_C$ \emph{admissible} if they start at $x$ and $y$, respectively, end at edge-nodes,
are vertex-disjoint, and together cover all $n$ vertex-nodes and all $n$ edge-nodes.
The paths may be listed in either order.

Write $C=v_0,e_0,v_1,\ldots,v_{n-1},e_{n-1},v_0$ with $v_0=x$, $v_j=y$.
Cutting the two incidences immediately before $x,y$ gives an admissible pair:
\[
v_0,e_0,\ldots,v_{j-1},e_{j-1}\qquad\text{and}\qquad v_j,e_j,\ldots,v_{n-1},e_{n-1}.
\]
For every admissible pair $(P,Q)$ use Lemma~\ref{lem:terminalcount} with $k=n$ and $S=V(H)$.
Since $\cF_P,\cF_Q$ are disjoint and the union of two distinct edges is larger than the smaller one,
\[
\begin{aligned}
n+b+c&\ge |A|+|B|\\
&\ge \min_{e\in\cF_P}|e|+\min_{f\in\cF_Q}|f|+b+c\\
&\ge \sigma(C)+b+c.
\end{aligned}
\]
The first inequality follows from \eqref{eq:terminalbound}, ruling out $\sigma(C)>n$.
Thus $n=2r+1\ge7$, $\sigma(C)=n$, and equality holds throughout for every admissible pair.

\smallskip\noindent\textbf{Claim.} \emph{In every admissible pair, $e^*$ is the last or penultimate edge of one path.
In the penultimate position, if $f$ is the following edge, then
\[
e^*\subsetneq f,\qquad |e^*|=r,\qquad |f|=r+1.
\]}

\noindent\emph{Proof of the claim.}
Every pair of edges with size sum $n$ contains $e^*$.
Thus $\min_{e\in\cF_P}|e|+\min_{f\in\cF_Q}|f|=n$ forces $e^*\in\cF_P\cup\cF_Q$.
If it is not terminal, we may name its path $P$, so $\cF_P=\{e^*,f\}$.
Equality in the union bound gives
\[
n-|e^*|\le |f|\le |e^*\cup f|=|e^*|+1.
\]
Since $|e^*|\le r$ and $n=2r+1$, all inequalities are equalities, proving the claim.
\hfill$\diamond$

\smallskip\noindent\textbf{Cutting in both directions.}
Write the local order on $C$ as
\[
\ldots,u_1,g,u_2,e^*,u_3,f,u_4,\ldots .
\]
When we cut immediately before $x,y$ in the forward direction, the claim requires one of them
to be $u_3$ or $u_4$. Cutting in the reverse direction requires one to be $u_2$ or $u_1$.
Up to the order of the endpoints, only $(u_2,u_3),(u_2,u_4),(u_1,u_3),(u_1,u_4)$ remain.
Removing $e^*$ solves $(u_2,u_3)$. Reversing $C$ exchanges the roles of $u_2,u_3$ and of $u_4,u_1$,
reducing $(u_1,u_3)$ to $(u_2,u_4)$.

\smallskip\noindent\textbf{Moving a suffix.}
Consider an admissible pair $(P,Q)$ in which $e^*$ is the penultimate edge of $P$,
followed by its terminal edge $f$. Write
\[
Q=w_1,g_1,\ldots,w_t,g_t.
\]
If $w_j\in f$ for some $2\le j\le t$, replace the pair by
\[
P'=P,w_j,g_j,\ldots,w_t,g_t,
\qquad Q'=w_1,g_1,\ldots,w_{j-1},g_{j-1}.
\]
The new pair is admissible: its paths partition the same nodes, retain the starts, and end at edge-nodes.
Both $f$ and $g_j$ now follow $e^*$ on $P'$,
contrary to the claim. Hence
\begin{equation}\label{eq:terminal-local}
f\subseteq (V(P)\cap V(H))\cup\{w_1\},
\end{equation}
where $V(P)\cap V(H)$ consists of the vertex-nodes on the incidence path $P$.

For $(x,y)=(u_2,u_4)$, the forward cut has $P=u_2,e^*,u_3,f$ and $w_1=u_4$.
By \eqref{eq:terminal-local}, $f\subseteq\{u_2,u_3,u_4\}$, contradicting $|f|=r+1\ge4$.

For $(x,y)=(u_1,u_4)$, the forward cut has $P=u_1,g,u_2,e^*,u_3,f$ and $w_1=u_4$.
By the same argument,
\[
f\subseteq\{u_1,u_2,u_3,u_4\},\qquad |f|=r+1.
\]
The reverse cut has $P=u_4,f,u_3,e^*,u_2,g$ and the other path starts at $u_1$.
Applying the claim and \eqref{eq:terminal-local} to this pair gives
\[
g\subseteq\{u_1,u_2,u_3,u_4\},\qquad |g|=r+1.
\]
Since $r+1\ge4$, the two inclusions imply $r=3$ and $f=g=\{u_1,u_2,u_3,u_4\}$, contradicting simplicity.
\end{proof}

\subsection{Paths of length two}
\begin{lemma}\label{lem:two}
\begin{enumerate}[label=(\roman*)]
\item Under the hypotheses of Theorem~\ref{thm:paths}, if $n\ne7$ or $\sigma(C)\ge n+1$,
each pair of distinct vertices is joined by a Berge path of length two in $H_C$.
\item If $H'$ is an $r$-graph on $n<2r$ vertices with $r\ge4$ and $\delta(H')\ge3$,
then each pair of distinct vertices is joined by a Berge path of length two in $H'$.
\end{enumerate}
\end{lemma}

\begin{proof}
Write $K=H_C$ in (i) and $K=H'$ in (ii).
In (i) designate one exceptional edge $e^*$ in either of the following situations.
For $\sigma(C)=n$ take the unique edge of size at most $(n-1)/2$.
For $\sigma(C)>n$ take the unique edge of size two, if any.
Otherwise, including in (ii), designate no edge.

Let $\cF$ consist of the edges of $K$ other than the designated edge, if any.
Each edge of $\cF$ has size at least three, and any two distinct members have size sum at least $n+1$.
If a designated edge $e^*$ has size two, the other sizes are at least $n-1$ in the strict case and at least $n-2$
in the equality case, where $n\ge9$. Thus in this situation two members of $\cF$ meet
in at least two vertices, and in at least three when $n\ge5$.
Finally $\delta(K)\ge2$ by Hamiltonicity in (i) and by hypothesis in (ii).
Each vertex therefore belongs to a member of $\cF$.

Suppose there is no two-edge Berge $(x,y)$-path.
For any two distinct edges $f$ and $g$ of $K$ with $x\in f$ and $y\in g$, we have
\begin{equation}\label{eq:twointer}
f\cap g\subseteq\{x,y\},
\end{equation}
since any other shared vertex $z$ gives $x,f,z,g,y$. This includes pairs involving $e^*$.

\smallskip\noindent\textbf{The same incidences in $\cF$.}
Suppose $f\in\cF$ contains $x$ but omits $y$.
For every $g\in\cF$ containing $y$, the sum bound and \eqref{eq:twointer} force
$f\cap g=\{x\}$ and $f\cup g=V(K)$. Thus $g=(V(K)\setminus f)\cup\{x\}$.
This is impossible if a designated edge has size two. Otherwise simplicity makes $g$ the unique member of $\cF$ containing $y$.
As $d_K(y)\ge2$, an exceptional edge must exist and contain $y$.
Both $f,g$ contain $x$, so \eqref{eq:twointer} applied with $e^*$ gives
$e^*\cap(f\cup g)\subseteq\{x,y\}$. This forces $|e^*|\le2$, a contradiction.
Exchanging $x,y$ establishes that a member of $\cF$ contains both or neither.

\smallskip\noindent\textbf{At most two common edges.}
Let $a=|\{e\in\cF:\{x,y\}\subseteq e\}|\ge1$. If $a\ge3$, choose three of them $f_1,f_2,f_3$.
By \eqref{eq:twointer} the sets $f_i\setminus\{x,y\}$ are disjoint and nonempty.
Each pair satisfies $|f_i|+|f_j|-4\ge n-3$. Adding gives
\[
2(n-2)\ge2\sum_{i=1}^3(|f_i|-2)\ge3(n-3).
\]
Thus $n\le5$, while nonemptiness gives $n\ge5$. Now $n=5$, each $|f_i|=3$ and $a=3$.
This excludes (ii) since $r\ge4$. In (i) an exceptional edge would require either $n\ge9$
or all remaining sizes at least $4$. Without an exceptional edge, at most one edge avoids both
$x,y$, since only three other vertices are available. Hence $|E(K)|\le4<5$, impossible in $H_C$.

\smallskip\noindent\textbf{The remaining incidences.}
We have $a\le2$, which excludes (ii). In (i), $x,y$ cannot be incident with exactly the same two
edges of $K$ and no others. Their four incidences would be forced into the Hamilton cycle
of the incidence graph, forming a separate four-cycle inside a cycle of length $2n\ge8$.
If $a=1$, both vertices would also have to belong to $e^*$, giving just this obstruction.
Thus $a=2$ and $e^*$ contains at least one of $x,y$.

Write $f,g$ for the two common edges. If $|e^*|=2$ and $n\ge5$,
then $|f\cap g|\ge3$, contradicting \eqref{eq:twointer}.
If $|e^*|=2$ and $n=4$, all three members of $\cF$ meet $\{x,y\}$ and hence
contain both vertices, contrary to $a=2$.

It remains that $n=2r+1\ge9$ and $\sigma(C)=n$. Here $f\cap g=\{x,y\}$,
so $|f\cup g|\ge2(r+1)-2=n-1$. By \eqref{eq:twointer}, $e^*$ meets this union
only in $\{x,y\}$, giving $|e^*|\le3$. The original pair bound now gives $|f|,|g|\ge n-3$.
Thus
\[
n\ge |f\cup g|\ge2(n-3)-2=2n-8,
\]
contrary to $n\ge9$.
\end{proof}

\subsection{The odd-order boundary}

\begin{proof}[Proof of the spanning odd-order case of Theorem~\ref{thm:shorten}]
Let $n=2r+1\ge7$ and let
\[
P=v_0,e_1,v_1,\ldots,e_m,v_m,\qquad x=v_0,\quad y=v_m,\quad m=n-1
\]
be a Berge Hamilton $(x,y)$-path with $\sigma(P)\ge n$.
If $\sigma(P)\ge n+1$, the result has already been proved.
Otherwise $\sigma(P)=n$, and there is exactly one supporting edge of size at most $r$,
say $e^*=e_k$. Every other support has size at least $r+1$.

Suppose no such path exists. Since $P$ spans, the trace sizes in Lemma~\ref{lem:traces}
are the edge sizes. For $k\notin\{i,i+1\}$, both sizes are at least $r+1$, so
\[
m+2=n+1\le |e_i|+|e_{i+1}|\le m+2.
\]
Thus \eqref{eq:pathequality} holds for every adjacent pair avoiding $e^*$.

If neither $(e_1,e_2)$ nor $(e_{m-2},e_{m-1})$ contains $e^*$, we have
$y\in e_1$ and $x\in e_{m-1}$. The path
\[
x,e_{m-1},v_{m-2},e_{m-2},\ldots,v_1,e_1,y
\]
then has length $m-1$. Hence $k\in\{1,2,m-2,m-1\}$.
Reverse $P$, writing $e'_i=e_{m+1-i}$ and exchanging $x,y$.
The same restriction in the reversed order translates to $k\in\{2,3,m-1,m\}$.
For $m\ge6$ the intersection is $\{2,m-1\}$. By reversal we may take $k=2$ in this contradiction argument.

Equality at every index $3\le i<m$ gives
\[
x\in e_{m-1}\cap e_m,\qquad y\in e_j\quad(3\le j\le m-2).
\]
We show $e_1=\{x,v_1\}$. If $v_2\in e_1$, we could bypass $v_1$, so $v_2\notin e_1$.
Also $y\notin e_1$, since otherwise the preceding displayed path works.
For $3\le j\le m-2$, if $v_j\in e_1$, take
\[
x,e_{m-1},v_{m-2},\ldots,v_j,e_1,v_1,\ldots,v_{j-1},e_j,y.
\]
The decreasing and increasing runs use their original supports, with a one-vertex run using no edge.
This path omits $v_{m-1}$ and $e_m$. If $v_{m-1}\in e_1$, take
\[
x,e_m,v_{m-1},e_1,v_1,e_2,\ldots,v_{m-3},e_{m-2},y.
\]
This omits $v_{m-2}$ and $e_{m-1}$. Both constructions have length $m-1$, excluding all these incidences.
Since $P$ spans, this proves the claim about $e_1$, contradicting $|e_1|\ge r+1$.
\end{proof}

\begin{lemma}\label{lem:short-odd}
Suppose $n=2r+1\ge7$ and $\sigma(C)=n$ in Theorem~\ref{thm:paths}.
Let $e^*$ be the unique supporting edge of size at most $r$.
For every pair of distinct vertices $x,y$, $H_C$ contains a Berge $(x,y)$-path
of length at least $n-3$ avoiding $e^*$.
\end{lemma}

\begin{proof}
By Lemma~\ref{lem:hc}, take a Berge Hamilton $(x,y)$-path
\[
P=v_0,e_1,v_1,\ldots,e_m,v_m,\qquad x=v_0,\quad y=v_m,\quad m=n-1.
\]
If $e^*\notin E(P)$, there is nothing to prove. Otherwise let $e^*=e_j$ and
put $\cF=E(C)\setminus\{e^*\}$.
We construct two vertex-disjoint incidence paths starting at $x,y$, ending at edge-nodes,
and using $k\ge n-2$ edges of $\cF$ in total.

If $1<j<m$, remove the three consecutive nodes $v_{j-1},e_j,v_j$ from the incidence path for $P$.
The two remaining paths, oriented from $x,y$, use $k=m-1=n-2$ edges.

Otherwise reverse $P$ and exchange $x,y$ if needed to make $j=1$. Write
\[
Q=v_1,e_2,v_2,\ldots,e_m,y.
\]
Here $x$ is outside $V(Q)$. Each vertex lies in at least one member of $\cF$,
since it uses two edges on $C$. We need an edge $f\in\cF\setminus\{e_m\}$ containing $x$.
If $e_m$ is the sole member containing $x$, some member other than $e_m$ must contain $y$.
Otherwise $x,y$ would each be incident with just $e^*,e_m$.
Their four incidences would be forced into the incidence Hamilton cycle of $H_C$,
forming a separate four-cycle, which is impossible since $2n\ge14$. In this case replace the last vertex $y$ of $Q$ by $x$
using $e_m$, then interchange the names $x,y$. Now $Q$ ends at $y$ and such an $f$ exists
for the outside vertex $x$.

If $f\notin E(Q)$, use the paths
\[
x,f\qquad\text{and}\qquad y,e_m,v_{m-1},\ldots,v_2,e_2.
\]
These use $k=m=n-1$ edges. If $f=e_i$ for $2\le i<m$, use
\[
x,e_i,v_{i-1},e_{i-1},\ldots,v_2,e_2\qquad\text{and}\qquad
y,e_m,v_{m-1},\ldots,v_{i+1},e_{i+1}.
\]
For $i=2$ the first path is just $x,e_2$, and for $i=m-1$ the second is just $y,e_m$.
The two paths omit $v_1,v_i$ and partition the $k=m-1=n-2$ edges of $Q$.

In all three constructions, restrict the hypergraph to the $k$ selected edges on the original vertex set.
They avoid $e^*$, so any two have size sum at least $2r+2=n+1$.
Corollary~\ref{cor:join} gives a Berge $(x,y)$-path of length at least $k-1\ge n-3$ using only these edges.
\end{proof}

\begin{proof}[Proof of Theorem~\ref{thm:paths}]
Fix distinct $x,y$. Lemma~\ref{lem:hc} gives length $n-1$.
If $\sigma(C)>n$, apply Theorem~\ref{thm:shorten} repeatedly down to length three.
If $\sigma(C)=n$, the Hamilton path $P$ given by Lemma~\ref{lem:hc} satisfies
\[
E(P)\subseteq E(C)\quad\Longrightarrow\quad\sigma(P)\ge\sigma(C)=n.
\]
Apply the spanning odd-order case of Theorem~\ref{thm:shorten} to $P$ to obtain length $n-2$.
The path in Lemma~\ref{lem:short-odd} has all pair sums at least $n+1$, and this property
persists under edge deletion. Thus Theorem~\ref{thm:shorten} supplies every length
from $n-3$ down to three. If $n\ne7$ or $\sigma(C)\ge n+1$,
Lemma~\ref{lem:two}(i) gives length two as well. In each of $H_C$ and $H$,
distance one means that a common edge supplies the remaining length.
\end{proof}

\section{Applications and sharpness}\label{sec:sharp}

\subsection{Minimum degree conditions}
Given a cyclic order $w_0,\ldots,w_{q-1}$ on $q>r$ vertices, consider
\[
e_i=\{w_i,w_{i+1},\ldots,w_{i+r-1}\}\quad(0\le i<q),
\]
with indices modulo $q$. These $q$ edges are distinct, since $w_i$ is the unique member of $e_i$
whose predecessor is absent from $e_i$. Each vertex belongs to exactly $r$ intervals.
The intervals support the displayed cyclic order. In particular, in a complete $r$-graph
we can choose any order and then omit $e_{q-1}$ to obtain a Berge Hamilton path in the corresponding
linear order. Any prescribed sequence of distinct vertices can be realized by extending it to a full order
and taking the initial segment.

\begin{proof}[Proof of Corollary~\ref{cor:pan-degree}]
For $2r\ge n$ and $\delta(H)\ge r$, the Hamiltonicity theorem of Kostochka, Luo and McCourt
\cite{KLMcycles} (Theorem~1.7(b) in the preprint) gives a Berge Hamilton cycle.
Corollary~\ref{cor:uniform} yields vertex-pancyclicity. For sharpness use their Construction~3
in the preprint: set $q=n$ and delete one cyclic interval from the family above.
The resulting hypergraph has minimum degree $r-1$. Its $n-1$ edges cannot support a Berge Hamilton cycle.

Now suppose $3\le n/2<r<n$ and $\delta(H)\ge r-1$.
By Kostochka, Luo and McCourt \cite{KLMpaths} (Theorem~1.4(2) in the preprint),
any distinct $x,y$ are joined by a Berge Hamilton path.
Every pair of its edges has size sum $2r\ge n+1$. Repeated use of Theorem~\ref{thm:shorten}
gives all lengths down to three. Lemma~\ref{lem:two}(ii) applies because $r\ge4$ and $\delta(H)\ge3$.
It gives length two. A common edge gives length one whenever needed.

For sharpness specialize the example $H'_3$ of \cite{KLMpaths}, Section~2.1 of the preprint,
by deleting two consecutive cyclic intervals from the full family.
Their intersection has size $r-1$, so the minimum degree is exactly $r-2$.
The remaining $n-2$ edges do not suffice for any Berge Hamilton path.
\end{proof}

\begin{proof}[Proof of Corollary~\ref{cor:rainbow-degree}]
Since $2r\ge n$, the degree threshold in Chen, Jin and Wei \cite[Theorem~1.1]{CJW}
is $r$ in every layer. Fix a rainbow Berge Hamilton cycle $C$ given by that theorem and its color injection $\varphi$.
The supports are distinct as sets. Since $\sigma(C)=2r$, Theorem~\ref{thm:cycles} supplies
the required cycles of lengths $3,\ldots,n$ in $H_C$, and the length-two argument in Section~\ref{sec:triangles}
gives a Berge two-cycle there. When $2r>n$, Theorem~\ref{thm:paths} supplies the paths of lengths
$2,\ldots,n-1$ there. For each resulting object $P$, the restriction $\varphi|_{E(P)}$
is a valid coloring. The cycle $C$ and coloring $\varphi$ are fixed for all prescribed vertices and lengths.

The union is connected because it contains $C$. If two vertices are at distance one in the union,
choose any edge containing them and any layer containing that edge. This one-edge path may use
an edge outside $C$. For sharpness of both pancyclicity conclusions, take all layers equal
to the one-deletion example above, as in \cite{CJW}. Each has minimum degree $r-1$,
but their union has only $n-1$ edges.
\end{proof}

\subsection{Sharpness of the size-sum bounds}

\begin{proposition}\label{prop:sharp}
For $3\le r\le\lfloor n/2\rfloor$ there is a simple $r$-graph on $n$ vertices with exactly $n$ edges
that has a Berge Hamilton cycle but no Berge Hamilton $(x,y)$-path for some distinct $x,y$.
\end{proposition}

\begin{proof}
Start with the two complete $r$-graphs in the example $H'_1$ of \cite{KLMpaths}, Section~2.1
of the preprint. Interchanging their names if necessary, their vertex sets satisfy
\[
|X|=\lfloor n/2\rfloor+1,\qquad |Y|=\lceil n/2\rceil+1,\qquad X\cap Y=\{x,y\}.
\]
Each set has more than $r$ vertices. Use cyclic intervals to take a Hamilton $(x,y)$-path
in $X$ and a Hamilton $(y,x)$-path in $Y$. Their internal vertices are disjoint and they share
no support since $r>2$. Their concatenation gives a Hamilton cycle on $X\cup Y$.

No edge joins $X\setminus\{x,y\}$ to $Y\setminus\{x,y\}$.
All internal vertices of an $(x,y)$-path must therefore be on one side, and its length is at most
$\lceil n/2\rceil<n-1$. Retain just the $n$ supporting edges of the displayed Hamilton cycle.
The obstruction persists.
\end{proof}

When $n=2r$, Theorem~\ref{thm:cycles} makes this example vertex-pancyclic,
yet the prescribed pair has no Hamilton path.

\begin{proposition}\label{prop:triangle-obstruction}
For $3\le r<n/2$ there is an $n$-vertex $r$-graph with exactly $n$ edges and a Berge Hamilton cycle,
but with a vertex on no Berge triangle. For $n=2r\ge8$ the same conclusion holds
with edge sizes $r-1,r$ and minimum pair sum $n-1$.
\end{proposition}

\begin{proof}
Write $D=\{v,u_1,\ldots,u_p\}$ and $Z=\{z_1,\ldots,z_k\}$ for a partition of the vertices,
with $p=r$ when $n>2r$ and $p=r-1$ when $n=2r$. Thus $p\ge3$, $k=n-p-1\ge r$.
The only two edges containing $v$ will be
\[
e_0=D\setminus\{u_p\},\qquad
e_1=\begin{cases}D\setminus\{u_1\},&n>2r,\\D,&n=2r.\end{cases}
\]
The other available edges are
\[
f_{i,j}=\{u_i,z_j,z_{j+1},\ldots,z_{j+r-2}\}\quad(1\le i\le p,\ 1\le j\le k),
\]
with $z$-indices modulo $k$. They are distinct because each meets $D$ in exactly $\{u_i\}$
and the intervals on $Z$ have length $r-1<k$.

Use the cyclic order
\[
v,u_1,z_1,u_2,z_2,\ldots,u_{p-1},z_{p-1},z_p,\ldots,z_k,u_p,v.
\]
Use $e_0$ on departure from $v$ and $e_1$ on return.
For a consecutive pair $u_i,z_j$ in either order use $f_{i,j}$.
For $z_j,z_{j+1}$ with $p-1\le j<k$ use $f_{1,j}$.
They contain the consecutive pair since $r\ge3$.
The two neighbors in $Z$ of each $u_i$ with $2\le i\le p-1$ have distinct indices.
The only mixed pair at $u_1$ uses $f_{1,1}$, whereas the consecutive pairs in $Z$ use
indices $j\ge p-1\ge2$. Thus all supports are distinct.
Counting the steps at $v$, between $D$ and $Z$, and within $Z$ gives
\[
2+(2p-2)+(k-p+1)=p+k+1=n.
\]
A triangle through $v$ would need a third edge containing two distinct vertices of $D\setminus\{v\}$,
which no $f_{i,j}$ does. Keep only the $n$ cycle supports.
If $n=2r$, only $e_0$ has size $r-1$, so the minimum pair sum is $2r-1=n-1$.
\end{proof}

\smallskip\noindent\textbf{Cycle threshold for every order.}
For odd $n\ge7$ use Proposition~\ref{prop:triangle-obstruction} with $r=(n-1)/2$,
and for even $n\ge8$ use its second construction. Both have $\sigma(C)=n-1$.
For $n=4,5$ the ordinary cycle has $\sigma(C)=4$ and no triangle. For $n=6$ take
\[
\begin{gathered}
\{v_0,v_1\},\quad\{v_0,v_1,v_2\},\quad\{v_0,v_2,v_3\},\\
\{v_1,v_3,v_4\},\quad\{v_1,v_4,v_5\},\quad\{v_0,v_2,v_5\}.
\end{gathered}
\]
These support $v_0,v_1,\ldots,v_5,v_0$ in order and $\sigma(C)=5$.
Only the fourth and fifth contain $v_4$. No other edge contains any of
$\{v_1,v_5\},\{v_1,v_3\},\{v_3,v_5\}$, so no triangle passes through $v_4$.

\smallskip\noindent\textbf{Path threshold for every order.}
For even $n\ge6$ use Proposition~\ref{prop:sharp} with $r=n/2$, giving $\sigma(C)=n$.
For odd $n\ge7$ take $r=(n-1)/2$ there, giving $\sigma(C)=n-1$ and showing that
the bound for lengths $3,\ldots,n-1$ is sharp.
For $n=4$ the ordinary four-cycle has $\sigma(C)=4$ and no Hamilton path between opposite vertices.

For $n=5$, take the following five edges:
\[
\begin{gathered}
\{v_0,v_1\},\quad\{v_0,v_1,v_2\},\quad\{v_0,v_2,v_3\},\\
\{v_0,v_3,v_4\},\quad\{v_0,v_2,v_4\}.
\end{gathered}
\]
They support $v_0,v_1,\ldots,v_4,v_0$ in order and $\sigma(C)=5$.
In any Hamilton $(v_0,v_2)$-path, the neighbors of $v_1$ would have to be $v_0,v_2$,
because all edges through $v_1$ are contained in $\{v_0,v_1,v_2\}$.
The subpath with base vertices $v_0,v_1,v_2$ would already join the endpoints,
leaving no place for $v_3,v_4$.

For $n=7$ use the vertex set $\{x,y,v_1,v_2,v_3,v_4,z\}$ and the edges
\[
\begin{gathered}
e=\{x,y,z\},\qquad f=\{x,y,v_1,v_2\},\qquad g=\{x,y,v_3,v_4\},\\
e_i=\{v_1,v_2,v_3,v_4,z\}\setminus\{v_i\}\quad(1\le i\le4).
\end{gathered}
\]
The order $x,y,v_1,v_2,z,v_4,v_3,x$ is supported by $e,f,e_4,e_3,e_1,e_2,g$ in that order.
Here $\sigma(C)=7$. The only edges containing either endpoint are $e,f,g$,
which meet pairwise in exactly $\{x,y\}$. Thus no Berge $(x,y)$-path of length two exists.
By Theorem~\ref{thm:paths}, all lengths $3,\ldots,6$ are nevertheless available for every
pair of distinct vertices.

\section*{Acknowledgements}
This work was supported by the National Natural Science Foundation of China (Grant No.~12171088).

\section*{Declaration of generative AI and AI-assisted technologies}
OpenAI ChatGPT/Codex was used for mathematical exploration, literature checks, drafting and editing.
The authors are responsible for verifying all arguments, references and claims.

\end{document}